\documentclass[
a4paper,
11pt,
DIV=14,
toc=bibliography, 
headsepline, 
parskip=half-,
abstract=true,
]{scrartcl}

\usepackage[centertags]{amsmath}
\usepackage[utf8]{inputenc}
\usepackage{enumerate,amsfonts,amssymb,amsthm,amsopn,cite,array,comment}

\usepackage[usenames]{color}
\definecolor{citegreen}{rgb}{0,0.6,0}
\definecolor{refred}{rgb}{0.8,0,0}
\usepackage[colorlinks, citecolor=citegreen, linkcolor=refred, urlcolor=black]{hyperref}

\title{Entropy rigidity for self-shrinking two-spheres in arbitrary codimension}
\author{Shengwen Wang}
\date{}

\newtheorem{thm}{Theorem}[section]
\newtheorem{lem}[thm]{Lemma}

\newtheorem{prop}[thm]{Proposition}
\newtheorem{claim}[thm]{Claim}

\theoremstyle{definition}

\numberwithin{equation}{section}

\newcommand{\R}{\mathbb{R}}

\newcommand{\Area}{\operatorname{Area}}

\newcommand{\printaddress}{%
\begin{flushleft}
\footnotesize
School of Mathematical Sciences, Queen Mary University of London\\
Mile End Road, London E1 4NS, UK\\
\textit{E-mail address:} \texttt{shengwen.wang@qmul.ac.uk}
\end{flushleft}
}

\begin{document}
\maketitle
\begin{abstract}
We prove that the round two-sphere uniquely minimizes entropy among smooth embedded self-shrinking surfaces diffeomorphic to \(S^2\) in \(\mathbb R^N\)  for any ambient dimension $N$. This confirms an entropy minimiser conjecture of Colding--Minicozzi \cite{CMComplexity} for the class of shrinking homeomorphic two spheres. The proof uses heat-trace estimates for the drift Laplacian on submanifolds, which also yield explicit codimension bounds.
\end{abstract}

%%%---------------------------------------------------------------------------

\section{Introduction}

The Colding--Minicozzi entropy for a submanifold $\Sigma^n\subset\mathbb R^{N}$ is
\begin{align*}
  \lambda(\Sigma)
  =\sup_{y\in\R^N,\,\rho>0}F(\rho\Sigma+y).
\end{align*}
where $F$ is the Gaussian area 
\begin{align*}
  F(\Sigma)=\frac{1}{(4\pi)^\frac{n}{2}}\int_\Sigma e^{-|x|^2/4}\,d\mu_\Sigma.
\end{align*}
The entropy $\lambda$ is invariant under rigid motions and dilations by definition and is non-increasing along mean curvature flow (MCF) by Huisken's monotonicity formula \cite{HuiskenMonotonicity}.

A surface $\Sigma\subset\R^N$ is a self-shrinker if
\begin{align}\label{ShrinkerEquation}
  \mathbf H_\Sigma+\frac{x^\perp}{2}=0,
\end{align}
where $\mathbf H_\Sigma$ is the mean curvature vector. Equivalently, the family $\{\sqrt{-t}\,\Sigma\}_{t<0}$ evolves by mean curvature flow. The critical points of entropy $\lambda$ are self shrinkers and they model the formation of singularities in MCF.

For $n\ge1$, let $\Lambda_n=\lambda(\mathbb S^n)$ denote the entropy
of the round $n$-sphere. By Stone's computation \cite{Stone}:
\[
  \Lambda_1=\sqrt{\frac{2\pi}{e}}
  >\Lambda_2=\frac4e>\Lambda_3>\cdots,
  \qquad \lim_{n\to\infty}\Lambda_n=\sqrt2.
\]

In this paper, we show that the round two sphere uniquely minimises entropy among all closed self-shrinking surfaces of genus zero in any codimension, confirming the conjecture of Colding--Minicozzi about the entropy of closed self-shrinkers of arbitrary codimension for self-shrinkers that are topologically two sphere \cite{CMComplexity}.

\begin{thm}\label{main}
Let $N\ge3$, and let $\Sigma\subset\R^N$ be a smooth closed embedded
self-shrinking surface diffeomorphic to a two sphere. Then
\[
  \lambda(\Sigma)\ge\frac4e=\Lambda_2,
\]
with equality if and only if it is a round two sphere
\[
  \Sigma=\{x\in P:|x|=2\}
\]
for some three-dimensional linear subspace $P\subset\R^N$.

Moreover, there exists a universal $\varepsilon>0$ such that
$\lambda(\Sigma)\le\Lambda_2+\varepsilon$ implies that $\Sigma$ is round.
%Moreover, if $\Sigma$ is not such a round sphere, then
%\[
%  \lambda(\Sigma)>\frac{37}{25}.
%\]
\end{thm}

In codimension one, Colding--Ilmanen--Minicozzi--White \cite{CIMW} proved that the round sphere uniquely minimises entropy
among closed self-shrinking hypersurfaces. Bernstein--Wang \cite{BW} established that round hyperspheres also minimize entropy among all smooth
closed embedded hypersurfaces of dimension $2\le n\le6$, and Zhu \cite{ZhuEntropy} extended this result to all dimensions. These entropy minimizers among closed hypersurfaces also satisfy a geometric stability property in the sense of Hausdorff distance under small perturbations of entropy by Bernstein--Wang \cite{BWHausdorff} for dimension $2$ and the author \cite{WangHausdorff} for arbitrary dimension. For the higher codimension case, Colding--Minicozzi \cite{CMComplexity} proved that a closed $n$-dimensional self-shrinker $\Sigma\subset\R^N$ lies in a linear subspace $P\subset\mathbb R^N$ with dimension of $P$ at most $C_n\lambda(\Sigma)$ for some dimensional constant $C_n$. Bernstein \cite{BernsteinConformalVolume} proved that closed embedded self-shrinking surface diffeomorphic to $\mathbb{RP}^2$ in any codimension has entropy above $\Lambda_2$.

We also obtain an explicit dimension bound of the linear subspace that closed self-shrinking surfaces live in (c.f. \cite[Theorem 0.3]{CMGaussianWillmore} and \cite[Corollary 0.8]{CMComplexity} ), that may be of independent interest.
\begin{thm}[Explicit codimension bound]\label{codim_bound}
Let $\Sigma\subset\mathbb R^N$ be a smooth closed embedded self-shrinking surface. Then $\Sigma$ is contained in a linear subspace $P\subset\mathbb R^N$ satisfying
\begin{align*}
    \dim P \le \frac{27}{4}\lambda(\Sigma)-3.
\end{align*}
In particular, if $\lambda(\Sigma)\le\Lambda_2$, then $\Sigma$ is
contained in a linear subspace of dimension at most six.
\end{thm}

Theorem~\ref{codim_bound} is a direct consequence of a heat trace upper bound for the drift Laplacian in terms of entropy that we deduced in Section~\ref{heat_trace}. For the case of diffeomorphic two-sphere, we then reduce the proof to ambient dimension $4$ in Lemma~\ref{LowEntropySphereLemma} (indeed this is the only place where diffeomorphic two-sphere assumption is used). In Section~\ref{Quadratic}, we further establish
a lower bound for the remaining heat trace using spectral
projections of quadratic coordinate functions. And the rigidity Theorem~\ref{main} is proved in Section~\ref{ProofMain} by using these upper and lower bounds against each other.

\paragraph{AI assistance statement.}
The author used ChatGPT to assist with drafting, the numerical argument,  literature searches, and checking mathematical calculations.
The author takes full responsibility for the writing, arguments, and conclusions of this paper.

\section{Preliminaries and notations}\label{Preliminary}
Throughout this paper, all smooth self-shrinkers are assumed
to be connected.
\subsection{Gaussian area and Gaussian Willmore energy for self shrinkers}

The entropy of a self shrinker $\Sigma$ is attained by the Gaussian area at scale $1$ centred at the origin
\begin{align*}
\lambda(\Sigma)=F(\Sigma).
\end{align*} 
We consider a smooth closed self-shrinking surface $\Sigma^2\subset\mathbb R^N$, satisfying \eqref{ShrinkerEquation}.  When the self shrinker has dimension $n=2$, the Gaussian area $F$ is 
\begin{align*}
F(\Sigma)=\frac1{4\pi}\int_\Sigma e^{-|x|^2/4}\,d\mu,
 \end{align*}
 and the Gaussian Willmore energy are
 \begin{align*}
 \mathcal W(\Sigma)=\frac1{4\pi}\int_\Sigma
 |\mathbf H|^2e^{-|x|^2/4}\,d\mu.
\end{align*}
Here we omitted the subscript and use $d\mu_\Sigma=d\mu$ when no confusion in the context.

\begin{lem}\label{DifferentiateGaussianLemma}
For every $\rho>0$,
\begin{equation}\label{DifferentiateGaussian}
 \frac{d}{d\rho}F(\rho\Sigma)
 =2\rho(1-\rho^2)\mathcal W(\rho\Sigma).
\end{equation}
\end{lem}

\begin{proof}
Since $\mathbf H=\Delta_\Sigma x=-x^\perp/2$ and
$\dim\Sigma=2$,
\begin{align*}
 \Delta_\Sigma|x|^2
 =&2\sum_i|\nabla_\Sigma x_i|^2+2\langle x,\mathbf H\rangle\\
 =&4-4|\mathbf H|^2.
\end{align*}
Together with $\nabla_\Sigma|x|^2=2x^\top$, this gives
\begin{align*}
 \operatorname{div}_\Sigma x^\top=&2-2|\mathbf H|^2,\\
 |x^\top|^2=&|x|^2-4|\mathbf H|^2.
\end{align*}
Moreover, using  $\nabla_\Sigma e^{-\rho^2|x|^2/4}=-\frac{\rho^2}{2}e^{-\rho^2|x|^2/4}x^\top$, the divergence theorem on $\Sigma$ yields
\begin{align}\label{Divergence_Identity}
 0
 &=\int_\Sigma\operatorname{div}_\Sigma
   \left(e^{-\rho^2|x|^2/4}x^\top\right)d\mu\\\nonumber
 &=\int_\Sigma
   \left(2-2|\mathbf H|^2-\frac{\rho^2}{2}|x^\top|^2\right)
   e^{-\rho^2|x|^2/4}\,d\mu\\\nonumber
 &=2\int_\Sigma
   \left(1-\frac{\rho^2|x|^2}{4}
          -(1-\rho^2)|\mathbf H|^2\right)
   e^{-\rho^2|x|^2/4}\,d\mu.
\end{align}
Scaling property of the Gaussian area in dimension $2$ is
\begin{align*}
 F(\rho\Sigma)=\frac{\rho^2}{4\pi}
 \int_\Sigma e^{-\rho^2|x|^2/4}\,d\mu.
\end{align*}
We differentiate with respect to $\rho$ and use \eqref{Divergence_Identity}
\[
\begin{aligned}
 \frac{d}{d\rho}F(\rho\Sigma)
 &=\frac{\rho}{2\pi}\int_\Sigma e^{-\rho^2|x|^2/4}\,d\mu
   -\frac{\rho^3}{8\pi}
    \int_\Sigma|x|^2e^{-\rho^2|x|^2/4}\,d\mu\\
 &=\frac{\rho}{2\pi}\int_\Sigma
   \left(1-\frac{\rho^2|x|^2}{4}\right)
   e^{-\rho^2|x|^2/4}\,d\mu\\
 &=\frac{\rho(1-\rho^2)}{2\pi}
   \int_\Sigma|\mathbf H|^2e^{-\rho^2|x|^2/4}\,d\mu.
\end{aligned}
\]
Finally, mean curvature $\mathbf H$ scales by $\rho^{-1}$ under dilation and so
\[
 \mathcal W(\rho\Sigma)
 =\frac1{4\pi}\int_\Sigma
   |\mathbf H|^2e^{-\rho^2|x|^2/4}\,d\mu.
\]
Substitution proves \eqref{DifferentiateGaussian}.
\end{proof}

Moreover, by \cite[Lemma~12.1]{CMComplexity},
\begin{align*}
 \mathcal W(\Sigma)\le F(\Sigma)=\lambda(\Sigma).
\end{align*}

\subsection{The drift Laplacian and its heat kernel}
\label{DriftLaplacian}

For a self shrinking surface $\Sigma^2\subset\mathbb R^N$, denote by $f=\frac{|x|^2}{4}$, and define the probability measure
\begin{align*}
 d\gamma=\frac{e^{-f}}{4\pi F(\Sigma)}\,d\mu,\qquad\text{with $\int_\Sigma d\gamma = \frac{F(\Sigma)}{F(\Sigma)}=1.$}
\end{align*}
and define the drift Laplacian by
\[
 \mathcal L u
 =\Delta_\Sigma u-\langle\nabla_\Sigma f,\nabla_\Sigma u\rangle
 =\Delta_\Sigma u-\frac12\langle x^\top,\nabla_\Sigma u\rangle.
\]
Integration by parts gives
\begin{align*}
 \int_\Sigma v\mathcal L u\,d\gamma
 =-\int_\Sigma\langle\nabla_\Sigma u,\nabla_\Sigma v\rangle\,d\gamma,
 \qquad (u,v\in C^\infty(\Sigma)).
\end{align*}

The operator $\mathcal L$ is an elliptic self-adjoint operator on the closed surface
$\Sigma$, in the inner product space $L^2(d\gamma)$. It has discrete spectrum and we write
\[
 \mathcal L\phi_j=-\mu_j\phi_j,\qquad
 0=\mu_0<\mu_1\le\mu_2\le\cdots,\qquad
 \mu_j\longrightarrow\infty,
\]
where eigenvalue is repeated in the sequence according to the dimension of its eigenspace, and $(\phi_j)$ is a real orthonormal basis of smooth eigenfunctions. with
ince $\Sigma$ is connected, the principal eigenvalue $\mu_0$ is simple and the eigenspace is spanned by $\phi_0=1$. 

The shrinker equation gives the following eigenfunctions (c.f. \cite[Section 1]{CMComplexity}):
\begin{align}\label{ShrinkerEigenfunctions}
 \mathcal L(1)=&0,\\\nonumber
 \mathcal L(x_i)=&-\frac12x_i,\\\nonumber
 \mathcal L(f-1)=&-(f-1).
\end{align}

For $t>0$, the heat kernel of the drift Laplacian $\mathcal L$ with respect to $d\gamma$ is
\begin{align*}
 H_t(x,y)=\sum_{j=0}^\infty
 e^{-t\mu_j}\phi_j(x)\phi_j(y).
\end{align*}
satisfying
$(\partial_t-\mathcal L_x)H_t(x,y)=0$. 

For
$h\in C^\infty(\Sigma)$,
\begin{align*}
 u(t,x)
 =\int_\Sigma H_t(x,y)h(y)\,d\gamma(y)
\end{align*}
solves 
\begin{align*}
\partial_tu=\mathcal L u,\qquad u(0,\cdot)=h
\end{align*}

For every $t>0$, the heat trace of $\mathcal L$ satisfies
\begin{align}\label{trace}
\sum_{j=0}^\infty e^{-t\mu_j}
=\int_\Sigma H_t(x,x)\,d\gamma(x)<\infty.
\end{align}

\section{Heat-trace estimates and dimension bounds}\label{heat_trace}

In this section, we bound the heat trace of the drift Laplacian in terms of entropy for closed self-shrinking surfaces in arbitrary codimension. We first construct an explicit supersolution for its heat kernel and estimate its integral on the diagonal. Since the coordinate functions are eigenfunctions with eigenvalue $1/2$, the resulting heat-trace estimate gives an explicit bound for the dimension of the linear span, proving Theorem~\ref{codim_bound}. Neither a genus assumption nor $F$-stability is required.

\begin{lem}\label{HeatTraceLemma}
Let $\Sigma^2\subset\mathbb R^N$ be a smooth closed connected
embedded self-shrinker. For every $t>0$, we bound the heat trace by Gaussian area and thus by the entropy,
\begin{align}\label{HeatTraceBound}
 \sum_{j=0}^{\infty}e^{-t\mu_j}
 &\le
 \frac{F\!\left(
   \sqrt{\frac{1-e^{-t/2}}{1+e^{-t/2}}}\,\Sigma
 \right)}{(1-e^{-t/2})^2}
 \le \frac{\lambda(\Sigma)}{(1-e^{-t/2})^2}.
\end{align}
Taking $t=2\log3$, the number of positive eigenvalues at most $1/2$ then satisfies
\begin{align}\label{LowEigenvalueCount}
 \#\{j\ge1:\mu_j\le\tfrac12\}
 \le \frac{27}{4}\lambda(\Sigma)-3,
\end{align}
here eigenvalues with multiplicity $k$ are counted $k$ times following the convention in Subsection \ref{DriftLaplacian}.

And using that the coordinate functions are eigenfunctions with eigenvalue $\frac{1}{2}$ by \eqref{ShrinkerEigenfunctions}, we get
\begin{align}\label{LinearSpanBound}
 \dim\operatorname{span}\Sigma
 \le \frac{27}{4}\lambda(\Sigma)-3.
\end{align}
\end{lem}

\begin{proof}
For $x,y\in\Sigma$ and $t>0$, define
\begin{align*}
 K_t(x,y)
 =\frac{F(\Sigma)e^{f(y)}}{1-e^{-t}}
 \exp\!\left(
   -\frac{|e^{-t/2}x-y|^2}{4(1-e^{-t})}
 \right).
\end{align*}
\begin{claim}
$K_t$ is a supersolution of the heat equation for every fixed $y\in\Sigma$.
\end{claim} 
\begin{proof}[Proof of Claim]
For any smooth ambient function $G$, the chain rule gives
\begin{align*}
 \nabla_\Sigma(G|_\Sigma)&=(DG)^\top,\\
 \Delta_\Sigma(G|_\Sigma)
 &=\operatorname{tr}_{T_x\Sigma}D^2G
   +\langle\mathbf H,DG\rangle.
\end{align*}
Since $\mathbf H=-x^\perp/2$ and $\nabla_\Sigma f=x^\top/2$,
we obtain
\begin{align}\label{L_on_G}
 \mathcal L(G|_\Sigma)
 &=\Delta_\Sigma(G|_\Sigma)
   -\frac12\langle x^\top,\nabla_\Sigma(G|_\Sigma)\rangle\\\nonumber
 &=\operatorname{tr}_{T_x\Sigma}D^2G
   -\frac12\langle x^\perp,DG\rangle
   -\frac12\langle x^\top,DG\rangle\\\nonumber
 &=\operatorname{tr}_{T_x\Sigma}D^2G
   -\frac12\langle x,DG\rangle.
\end{align}

For fixed $t>0,y\in\Sigma, x\in\mathbb R^N$, the spatial derivatives of $K_t(x,y)$ are
\begin{align*}
 D_xK_t
 &=-\frac{e^{-t/2}(e^{-t/2}x-y)}
          {2(1-e^{-t})}\,K_t,\\
 D_x^2K_t
 &=\left[
   \frac{e^{-t}(e^{-t/2}x-y)\otimes(e^{-t/2}x-y)}
        {4(1-e^{-t})^2}
   -\frac{e^{-t}}{2(1-e^{-t})}I
   \right]K_t.
\end{align*}
Taking the trace over the two-dimensional tangent space and using the calculation \eqref{L_on_G}, we find
\begin{align*}
 \mathcal L_xK_t
 =\left[
   -\frac{e^{-t}}{1-e^{-t}}
   +\frac{e^{-t}|(e^{-t/2}x-y)^\top|^2}
         {4(1-e^{-t})^2}
   +\frac{e^{-t/2}\langle x,e^{-t/2}x-y\rangle}
         {4(1-e^{-t})}
   \right]K_t.
\end{align*}

On the other hand,
\begin{align*}
 \partial_tK_t
 &=\left[
   -\frac{e^{-t}}{1-e^{-t}}
   -\frac14\partial_t
     \left(\frac{|e^{-t/2}x-y|^2}{1-e^{-t}}\right)
   \right]K_t\\
 &=\left[
   -\frac{e^{-t}}{1-e^{-t}}
   -\frac{
     2(1-e^{-t})
       \left\langle e^{-t/2}x-y,-\frac12e^{-t/2}x\right\rangle
     -e^{-t}|e^{-t/2}x-y|^2}
     {4(1-e^{-t})^2}
   \right]K_t\\
 &=\left[
   -\frac{e^{-t}}{1-e^{-t}}
   +\frac{e^{-t}|e^{-t/2}x-y|^2}{4(1-e^{-t})^2}
   +\frac{e^{-t/2}\langle x,e^{-t/2}x-y\rangle}
         {4(1-e^{-t})}
   \right]K_t.
\end{align*}
Subtracting, the first and third terms cancel, leaving
\begin{align*}
 (\partial_t-\mathcal L_x)K_t(x,y)
 &=\frac{e^{-t}
   \left(|e^{-t/2}x-y|^2
   -|(e^{-t/2}x-y)^\top|^2\right)}
   {4(1-e^{-t})^2}\,K_t(x,y)\\
 &=\frac{e^{-t}|(e^{-t/2}x-y)^\perp|^2}
   {4(1-e^{-t})^2}\,K_t(x,y)\ge0.
\end{align*}
\end{proof}

\begin{claim}
For every $h\in C^\infty(\Sigma)$,
\begin{align*}
 \lim_{t\downarrow0}\sup_{x\in\Sigma}
 \left|
   \int_\Sigma K_t(x,y)h(y)\,d\gamma(y)-h(x)
 \right|=0.
\end{align*}
\end{claim}

\begin{proof}[Proof of Claim]
By the definition of $d\gamma$,
\begin{align*}
 \int_\Sigma K_t(x,y)h(y)\,d\gamma(y)
 =
 \frac{1}{4\pi(1-e^{-t})}
 \int_\Sigma
 \exp\!\left(
   -\frac{|e^{-t/2}x-y|^2}{4(1-e^{-t})}
 \right)h(y)\,d\mu(y).
\end{align*}
As $t\downarrow0$, we have $1-e^{-t}\sim t$ and
$e^{-t/2}x-x=O(t)$, uniformly for $x\in\Sigma$.

Fix $0<r<\operatorname{inj}(\Sigma)$ and let $B_\Sigma(x,r)$
denote the geodesic ball of radius $r$ about $x$.
In geodesic normal coordinates $y=\exp_x(v)$, the area element is
\begin{align*}
 d\mu(y)=J_x(v)\,dv,
 \qquad J_x(v)=\sqrt{\det(g_{ij}(v))},
\end{align*}
where $dv$ is Euclidean measure on $T_x\Sigma$ and $g_{ij}$
are the metric coefficients in these coordinates.
Since $g_{ij}(0)=\delta_{ij}$ and $\partial_k g_{ij}(0)=0$ in geodesic normal coordinates,
Taylor expansion gives
\begin{align*}
 g_{ij}(v)=\delta_{ij}+O(|v|^2),
 \qquad J_x(v)=1+O(|v|^2).
\end{align*}
(The error estimates are uniform in $x$ by compactness of $\Sigma$.)

Since $\Sigma$ is a smooth submanifold, we also have
\begin{align*}
 \exp_x(v)=x+v+O(|v|^2)
\end{align*}
uniformly in $x$. So for small $r$, we have
\begin{align}\label{Exp_map_LowerBound}
 |\exp_x(v)-x|\ge\frac12|v|
 \qquad (|v|<r).
\end{align}

Making the change of variables $v=\sqrt t\,\xi$, we obtain
\begin{align}\label{Variable_v_to_xi}
 &\frac{1}{4\pi(1-e^{-t})}
 \int_{B_\Sigma(x,r)}
 \exp\!\left(
   -\frac{|e^{-t/2}x-y|^2}{4(1-e^{-t})}
 \right)h(y)\,d\mu(y)\\\nonumber
 =&
 \frac{t}{4\pi(1-e^{-t})}
 \int_{\substack{\xi\in T_x\Sigma\\|\xi|<r/\sqrt t}}
 \exp\!\left(
   -\frac{|e^{-t/2}x-\exp_x(\sqrt t\,\xi)|^2}
          {4(1-e^{-t})}
 \right)
 h(\exp_x(\sqrt t\,\xi))J_x(\sqrt t\,\xi)\,d\xi.
\end{align}
For $|v|<r$ (i.e.$|\xi|<r/\sqrt t$),  we have
\begin{align*}
 &|e^{-t/2}x-\exp_x(\sqrt t\,\xi)|^2\\
 =&\left|
   (\exp_x(\sqrt t\,\xi)-x)-(e^{-t/2}x-x)
   \right|^2\\
 =&\frac12|\exp_x(\sqrt t\,\xi)-x|^2
   -|e^{-t/2}x-x|^2\\
 &+\frac12\left|
   (\exp_x(\sqrt t\,\xi)-x)-2(e^{-t/2}x-x)
   \right|^2\\
 \ge&\frac12|\exp_x(\sqrt t\,\xi)-x|^2
   -|e^{-t/2}x-x|^2\\
 \ge&\frac12\left(\frac{\sqrt t}{2}|\xi|\right)^2-Ct^2\qquad\text{(by \eqref{Exp_map_LowerBound}, that $|e^{-t/2}-1|\le t/2$ and that $|x|\leq C$ on  compact $\Sigma$)}\\
 =&\frac t8|\xi|^2-Ct^2.
\end{align*}
Since $\frac{t}{2}\le1-e^{-t}\le t$ for small $t$, we obtain
\begin{align*}
 \exp\!\left(
 -\frac{|e^{-t/2}x-\exp_x(\sqrt t\,\xi)|^2}
        {4(1-e^{-t})}
 \right)
 &\le e^{Ct}e^{-|\xi|^2/32},\\
 \frac{t}{4\pi(1-e^{-t})}
 \bigl|h(\exp_x(\sqrt t\,\xi))\bigr|J_x(\sqrt t\,\xi)
 &\le C_{h,r}.
\end{align*}
Thus the absolute value of the rescaled integrand is bounded
by $Ce^{-|\xi|^2/32}$, independently of $x$ and small $t$. And the whole integrand in \eqref{Variable_v_to_xi} converges uniformly
\begin{align*}
& \lim_{t\rightarrow0}\frac{t}{4\pi(1-e^{-t})}
 \exp\!\left(
   -\frac{|e^{-t/2}x-\exp_x(\sqrt t\,\xi)|^2}
          {4(1-e^{-t})}
 \right)
 h(\exp_x(\sqrt t\,\xi))J_x(\sqrt t\,\xi)\\
 =& \frac1{4\pi}e^{-|\xi|^2/4}h(x).
\end{align*}

Taking limit $t\rightarrow0$ in \eqref{Variable_v_to_xi} then gives
\begin{align}\label{LocalKernelLimit}
 \lim_{t\downarrow0}
 \int_{B_\Sigma(x,r)}K_t(x,y)h(y)\,d\gamma(y)
 =\frac{h(x)}{4\pi}
 \int_{\mathbb R^2}e^{-|\xi|^2/4}\,d\xi
 =h(x),
\end{align}
uniformly in $x$.

For $y\in\Sigma\setminus B_\Sigma(x,r)$, the extrinsic distance $\min|x-y|\ge\delta>0$ for some $\delta$ independent of $x$ and 
\begin{align*}
 |e^{-t/2}x-y|
 &\ge |x-y|-|e^{-t/2}x-x|
 \ge\delta-Ct
 \ge\frac{\delta}{2},\qquad\text{for small $t$}.
\end{align*}
Consequently, as $t\rightarrow0$,
\qquad\begin{align*}
 &\sup_{x\in\Sigma}
 \left|\int_\Sigma K_t(x,y)h(y)\,d\gamma(y)-h(x)\right|\\
 \le&
 \sup_{x\in\Sigma}
 \left|
 \int_{B_\Sigma(x,r)}K_t(x,y)h(y)\,d\gamma(y)-h(x)
 \right|
 +\sup_{x\in\Sigma}
 \left|
 \int_{\Sigma\setminus B_\Sigma(x,r)}
 K_t(x,y)h(y)\,d\gamma(y)
 \right|\\
 \le&
 \sup_{x\in\Sigma}
 \left|
 \int_{B_\Sigma(x,r)}K_t(x,y)h(y)\,d\gamma(y)-h(x)
 \right|
 +\frac{\|h\|_{L^\infty(\Sigma)}\Area(\Sigma)}
        {4\pi(1-e^{-t})}
   e^{-\delta^2/(16(1-e^{-t}))}\\
 \le&
 \sup_{x\in\Sigma}
 \left|
 \int_{B_\Sigma(x,r)}K_t(x,y)h(y)\,d\gamma(y)-h(x)
 \right|
 +\frac{C_{h,r}}{t}e^{-\delta^2/(16t)}\\
 \rightarrow&0,
\end{align*}
 finishing the proof of Claim.

\end{proof}

For every smooth $h\ge0$, the two claims and the maximum
principle give
\begin{align*}
 \int_\Sigma H_t(x,y)h(y)\,d\gamma(y)
 \le \int_\Sigma K_t(x,y)h(y)\,d\gamma(y).
\end{align*}
Since this holds for every smooth $h\ge0$, we have
$H_t(x,y)\le K_t(x,y)$.
Using \eqref{trace} and integrating on the diagonal gives
\begin{align*}
 \sum_{j=0}^{\infty}e^{-t\mu_j}
 &\le \int_\Sigma K_t(x,x)\,d\gamma(x)\\
 &=\frac{1}{4\pi(1-e^{-t})}
 \int_\Sigma
 \exp\!\left(
   -\frac{1-e^{-t/2}}{1+e^{-t/2}}\frac{|x|^2}{4}
 \right)d\mu\\
 &=\frac{F\!\left(
   \sqrt{\frac{1-e^{-t/2}}{1+e^{-t/2}}}\,\Sigma
 \right)}{(1-e^{-t/2})^2}\\
  &\leq\frac{\lambda\!\left(\Sigma
 \right)}{(1-e^{-t/2})^2}
\end{align*}
which proves \eqref{HeatTraceBound}.

The constant eigenfunction contributes $1$ to the heat trace,
and each positive eigenvalue at most $1/2$ contributes at least
$e^{-t/2}$. Hence
\begin{align*}
 1+e^{-t/2}\#\{j\ge1:\mu_j\le\tfrac12\}
 \le \sum_{j=0}^{\infty}e^{-t\mu_j}
 \le \frac{\lambda(\Sigma)}{(1-e^{-t/2})^2}.
\end{align*}
Taking $t=2\log3$ proves \eqref{LowEigenvalueCount}.

Finally, the coordinate functions have eigenvalue $\frac{1}{2}$ by
\eqref{ShrinkerEigenfunctions}, so \eqref{LinearSpanBound}
follows from \eqref{LowEigenvalueCount}.
\end{proof}
Now we can prove an explicit dimension bound that the shrinker lives in.

\begin{proof}[Proof of Theorem~\ref{codim_bound}]
\eqref{LinearSpanBound} gives the entropy dependent bound in Theorem~\ref{codim_bound}.

If $\lambda(\Sigma)\le\Lambda_2=\frac{4}{e}$, then
$\dim P\le27/e-3<7$, so $\dim P\le6$.
\end{proof}

When $\Sigma$ is a diffeomorphic two sphere and
$\lambda(\Sigma)\le\frac{4}{e}$, we have improved dimension bound.
\begin{lem}\label{LowEntropySphereLemma}
Let $\Sigma\subset\mathbb R^N$ be a smooth closed embedded
self-shrinker diffeomorphic to $S^2$, with
$\lambda(\Sigma)\le\frac{4}{e}$.
If $\Sigma$ is not round, then
\begin{align*}
 \dim\operatorname{span}\Sigma=4,
 \qquad 0<\mu_1\le\mu_2<\frac12,
\end{align*}
Moreover, $f-1$ is a nonzero eigenfunction with eigenvalue $1$.
\end{lem}

\begin{proof}
Write $d=\dim\operatorname{span}\Sigma$.
If $d\le3$, Brendle's theorem \cite{BrendleShrinker}
would imply that $\Sigma$ is round. Thus $d\ge4$,
and there are $d$ linearly independent coordinate
eigenfunctions with eigenvalue $1/2$.

By the multiplicity bound for small eigenvalues \cite[Theorem~3.1]{BerardHelffer} (c.f. \cite[Theorem~1 and the following Remark~(ii)]{HHN} ), the eigenspace of $\mu_2$ has dimension at most three.
Since the eigenspace at $1/2$ has dimension at least $d\ge4$,
we have $\mu_2<1/2$.
Consequently, \eqref{LowEigenvalueCount} gives
\begin{align*}
 d+2
 &\le\#\{j\ge1:\mu_j\le\tfrac12\}\\
 &\le\frac{27}{4}\lambda(\Sigma)-3
 \le\frac{27}{e}-3\\
 &<7.
\end{align*}
Since $d\ge4$ is an integer, $d=4$.

After a rotation, regard $\Sigma$ as a surface in
$\mathbb R^4$.
If $f-1$ vanished identically, then
$\Sigma\subset\mathbb S^3(2)$ and the shrinker equation
would make $\Sigma$ minimal in $\mathbb S^3(2)$.
Its Hopf differential is holomorphic and hence vanishes
on $S^2$, so $\Sigma$ would be totally geodesic,
contrary to $d=4$.
Thus $f-1$ is nonzero, and \eqref{ShrinkerEigenfunctions}
gives its eigenvalue.
\end{proof}

\begin{prop}\label{RefinedHeatTrace}
For every smooth closed embedded self-shrinking surface
$\Sigma$ and $0<\rho\le1$,
\begin{align}\label{GaussianAreaUpperBound}
 F(\rho\Sigma)
 \le\lambda(\Sigma)
 -\frac12(1-\rho^2)^2\mathcal W(\Sigma).
\end{align}
If, in addition, $\Sigma$ is diffeomorphic to $S^2$,
is not round, and $\lambda(\Sigma)\le\frac{4}{e}$, then
for every $t>0$,
\begin{align}\label{RemainingHeatTrace}
 0
 &\le\sum_{\mu_j>1/2}e^{-t\mu_j}-e^{-t}\nonumber\\
 &<
 \frac{\lambda(\Sigma)}{(1-e^{-t/2})^2}
 -\frac{2e^{-t}}{(1-e^{-t})^2}\mathcal W(\Sigma)
 -1-6e^{-t/2}-e^{-t}.
\end{align}
\end{prop}

\begin{proof}
For $0<s\le1$, scaling gives
\begin{align*}
 \mathcal W(s\Sigma)
 =\frac1{4\pi}\int_\Sigma
 |\mathbf H|^2e^{-s^2f}\,d\mu
 \ge\mathcal W(\Sigma).
\end{align*}
Integrating \eqref{DifferentiateGaussian}, we obtain
\begin{align*}
 \lambda(\Sigma)-F(\rho\Sigma)&= F(\Sigma)-F(\rho\Sigma)\\
 &=\int_\rho^1
 2s(1-s^2)\mathcal W(s\Sigma)\,ds\\
 &\ge\mathcal W(\Sigma)
 \int_\rho^1 2s(1-s^2)\,ds\\
 &=\frac12(1-\rho^2)^2\mathcal W(\Sigma),
\end{align*}
which proves \eqref{GaussianAreaUpperBound}.

So taking
$\rho=\sqrt{(1-e^{-t/2})/(1+e^{-t/2})}$
and using the first inequality in \eqref{HeatTraceBound} gives
\begin{align*}
 \sum_{j=0}^{\infty}e^{-t\mu_j}
 &\le \frac{F(\rho\Sigma)}{(1-e^{-t/2})^2}\\
 &\le
 \frac{\lambda(\Sigma)-\frac12(1-\rho^2)^2\mathcal W(\Sigma)}
      {(1-e^{-t/2})^2}\\
 &=
 \frac{\lambda(\Sigma)}{(1-e^{-t/2})^2}
 -\frac{2e^{-t}}{(1-e^{-t})^2}\mathcal W(\Sigma),
\end{align*}

Under the diffeomorphic $\mathbb S^2$ assumption,
Lemma~\ref{LowEntropySphereLemma} provides two eigenfunctions
below $1/2$ and four independent coordinate eigenfunctions
at $1/2$. Thus
\begin{align*}
 0
 &\le \sum_{\mu_j>1/2}e^{-t\mu_j}-e^{-t}\\
 &\le \sum_{j=0}^{\infty}e^{-t\mu_j}
 -1-e^{-t\mu_1}-e^{-t\mu_2}-4e^{-t/2}-e^{-t}\\
 &< \sum_{j=0}^{\infty}e^{-t\mu_j}
 -1-6e^{-t/2}-e^{-t}\\
 &\le
 \frac{\lambda(\Sigma)}{(1-e^{-t/2})^2}
 -\frac{2e^{-t}}{(1-e^{-t})^2}\mathcal W(\Sigma)
 -1-6e^{-t/2}-e^{-t},
\end{align*}
which proves \eqref{RemainingHeatTrace}.

\end{proof}

\section{Quadratic coordinate functions and a lower heat-trace bound}
\label{Quadratic}

Our aim is to prove Proposition~\ref{QuadraticHeatTraceLowerBound},
which gives a lower bound for the remaining heat trace in
\eqref{RemainingHeatTrace}. In each eigenspace, we divide the sum
of the squared projection coefficients of $Q=xx^T-fI$ by the upper
bound for a single squared coefficient from Lemma~\ref{QuadraticCoefficient}
to obtain a lower bound for the dimension. We then weight each dimension
bound by $e^{-t\mu}$ and sum, using Lemma~\ref{RadialQuadraticCoefficient}
to account for the omitted direction $f-1$.

Throughout this section, let $\Sigma$ be a nonround self-shrinking
two-sphere with $\lambda(\Sigma)\le \frac{4}{e}$. By
Lemma~\ref{LowEntropySphereLemma}, we may identify its linear span
with $\mathbb R^4$. Write
\[
 \mathbb E_\gamma[u]=\int_\Sigma u\,d\gamma,
 \qquad
 \omega=\mathbb E_\gamma[|\mathbf H|^2]
       =\frac{\mathcal W(\Sigma)}{\lambda(\Sigma)}.
\]
For each $x\in\Sigma$, let
\[
 \Pi(x)\colon\mathbb R^4\longrightarrow T_x\Sigma\subset\mathbb R^4,
 \qquad v\longmapsto v^\top,
\]
be the orthogonal projection onto the tangent plane at $x$. Thus $\Pi$ is a $4\times4$ matrix-valued function on $\Sigma$, and
its Gaussian average $\mathbb E_\gamma[\Pi]$ is the $4\times4$ matrix.  Set
\begin{align}\label{QuadraticNotations}
 \delta_\Pi=&\bigl|\mathbb E_\gamma[\Pi]-\tfrac12 I\bigr|,\\\nonumber
 Q=&xx^T-fI,\\\nonumber
 \widehat Q_j=&\mathbb E_\gamma[Q\phi_j],
\end{align}
where $I$ is the $4\times4$ identity and matrix norm $\bigl|\cdot\bigr|$ is
Hilbert--Schmidt norm. Thus $(\widehat Q_j)_{ik}$ is the coefficient of $x_i x_k-f\delta_{ik}$
along $\phi_j$ in the orthonormal eigenbasis of the drift Laplacian
introduced in Subsection~\ref{DriftLaplacian}.

We first compute how the drift Laplacian acts on the matrix $Q$.

\begin{lem}\label{QuadraticDriftIdentity}
The matrix $Q=xx^T-fI$ satisfies
\[
 \mathcal L Q+Q=2\Pi-I,
\]
where $\mathcal L$ acts on each entry. In particular, its constant
coefficient satisfies
\[
 \widehat Q_0=2\mathbb E_\gamma[\Pi]-I,
 \qquad |\widehat Q_0|^2=4\delta_\Pi^2.
\]
\end{lem}

\begin{proof}
Let $e_i$ be the $i$th standard basis vector of $\mathbb R^4$, $\nabla x_i=\Pi e_i$. We have
\begin{align*}
 \langle\nabla x_i,\nabla x_k\rangle
 =\langle\Pi e_i,\Pi e_k\rangle
 =\langle e_i,\Pi e_k\rangle
 =\Pi_{ik}.
\end{align*}
By \eqref{ShrinkerEigenfunctions},
$\mathcal L x_i=-x_i/2$ and $\mathcal L f=1-f$. we get
\begin{align*}
 \mathcal L(x_i x_k)
 &=x_i\mathcal L x_k+x_k\mathcal L x_i
   +2\langle\nabla x_i,\nabla x_k\rangle\\
 &=-\tfrac12 x_i x_k-\tfrac12 x_i x_k+2\Pi_{ik}\\
 &=-x_i x_k+2\Pi_{ik}.
\end{align*}
And thus $Q_{ik}=x_i x_k-f\delta_{ik}$ satisfies
\begin{align*}
 (\mathcal L Q+Q)_{ik}
 &=\mathcal L(x_i x_k)+x_i x_k-(\mathcal L f+f)\delta_{ik}\\
 &=(-x_i x_k+2\Pi_{ik})+x_i x_k-(1-f+f)\delta_{ik}\\
 &=2\Pi_{ik}-\delta_{ik},
\end{align*}
namely $\mathcal L Q+Q=2\Pi-I$.

Notice $ \int_\Sigma \mathcal L Q_{ik}\,d\gamma=0$ from integration by parts. Using $\phi_0=1$ and $\int_\Sigma d\gamma=1$ we obtain
\begin{align*}
 \widehat Q_0
 &=\int_\Sigma Q\phi_0\,d\gamma\\
  &=\int_\Sigma(\mathcal L Q+Q)\,d\gamma\\
 &=\int_\Sigma(2\Pi-I)\,d\gamma\\
&  =2\mathbb E_\gamma[\Pi]-I.
\end{align*}
And by notations in \eqref{QuadraticNotations},
\begin{align*}
&|\widehat Q_0|^2\\
 =&\bigl|2(\mathbb E_\gamma[\Pi]-\tfrac12 I)\bigr|^2\\
 =&4\bigl|\mathbb E_\gamma[\Pi]-\tfrac12 I\bigr|^2\\
 =&4\delta_\Pi^2.
\end{align*}
\end{proof}

We next use Lemma~\ref{QuadraticDriftIdentity} to compute three
spectral sums for $Q$.

\begin{lem}\label{QuadraticMoments}
The coefficients $\widehat Q_j$ satisfy
\begin{align*}
 \sum_{j\ge1}|\widehat Q_j|^2
 &=24-12\omega-4\delta_\Pi^2,\\
 \sum_{j\ge1}\mu_j|\widehat Q_j|^2
 &=20-4\omega,\\
 \sum_{j\ge1}(\mu_j-1)^2|\widehat Q_j|^2
 &=4-4\delta_\Pi^2.
\end{align*}
\end{lem}

\begin{proof}
Since $\mathcal L f=1-f$, 
\begin{align*}
\mathbb E_\gamma[f]=&1\qquad\text{(using integration by parts)},\\
f\mathcal Lf=&f-f^2.
\end{align*}
And so
\begin{align*}
 \mathbb E_\gamma[f^2]-1&= \mathbb E_\gamma[f^2]-2\mathbb E_\gamma[f]+1\\
 &=\mathbb E_\gamma[(f-1)^2]\\
 &=-\mathbb E_\gamma[(f-1)\mathcal L(f-1)]\\
  &=\mathbb E_\gamma[|\nabla (f-1)|^2]\qquad\text{(using integration by parts)}\\
   &=\mathbb E_\gamma[|\nabla f|^2]\\
 &=\mathbb E_\gamma[f-|\mathbf H|^2]\\
 &=1-\omega,
\end{align*}
where in the second last identity we used shrinker equation $
 |\nabla_\Sigma f|^2
 =\frac{|x^\top|^2}{4}
 =\frac{|x|^2-|x^\perp|^2}{4}
 =f-|\mathbf H|^2$.

Thus 
\begin{align}\label{Average_f_and_coordinate}
\mathbb E_\gamma[f^2]=&2-\omega,\\\nonumber
 \mathbb E_\gamma[|x^\top|^2]
 =&4\,\mathbb E_\gamma[f-|\mathbf H|^2]
 =4(1-\omega).
\end{align}

Since $|x|^2=4f$, $\operatorname{tr}Q=0$ and
$\operatorname{tr}\Pi=2$, the Hilbert--Schmidt inner product gives
\begin{align*}
 |Q|^2
 &=|x|^4-2f|x|^2+4f^2=12f^2,\\
 \langle Q,2\Pi-I\rangle
 &=2\bigl(x^T\Pi x-f\operatorname{tr}\Pi\bigr)
   =2|x^\top|^2-4f,\\
 |2\Pi-I|^2
 &=\operatorname{tr}(4\Pi^2-4\Pi+I)=4.
\end{align*}

Applying Parseval's identity to each entry of $Q$ and using
$|\widehat Q_0|^2=4\delta_\Pi^2$, we get
\begin{align*}
\sum_{j\ge1}|\widehat Q_j|^2
 =&\mathbb E_\gamma[|Q|^2]-|\widehat Q_0|^2\\
 =&12(2-\omega)-4\delta_\Pi^2.
\end{align*}
For the second sum, since $\mu_0=0$,
\begin{align*}
 \sum_{j\ge1}\mu_j|\widehat Q_j|^2
 &=\mathbb E_\gamma[\langle Q,-\mathcal LQ\rangle]\\
 &=\mathbb E_\gamma[\langle Q,Q-2\Pi+I\rangle]
   \qquad\text{(Lemma~\ref{QuadraticDriftIdentity})}\\
 &=\mathbb E_\gamma\!\left[
   |Q|^2-2\langle xx^T-fI,\Pi\rangle
        +\langle xx^T-fI,I\rangle\right]\\
 &=\mathbb E_\gamma\!\left[
   |Q|^2-2\bigl(x^T\Pi x-f\operatorname{tr}\Pi\bigr)
        +(|x|^2-4f)\right]\\
 &=\mathbb E_\gamma\!\left[
   12f^2-2\bigl(|x^\top|^2-2f\bigr)+(4f-4f)\right]\\
 &=12\mathbb E_\gamma[f^2]-2\mathbb E_\gamma[|x^\top|^2]
   +4\mathbb E_\gamma[f]\\
 &=12(2-\omega)-2\cdot4(1-\omega)+4\\
 &=20-4\omega.
\end{align*}
Finally, the coefficient of $\mathcal L Q+Q$ along $\phi_j$ is
$(1-\mu_j)\widehat Q_j$. Hence
\begin{align*}
 \sum_{j\ge1}(\mu_j-1)^2|\widehat Q_j|^2
 &=\mathbb E_\gamma[|\mathcal L Q+Q|^2]-|\widehat Q_0|^2\\
 &=\mathbb E_\gamma[|2\Pi-I|^2]-4\delta_\Pi^2\\
 &=4-4\delta_\Pi^2.
\end{align*}
\end{proof}

We next bound each term in the second identity of
Lemma~\ref{QuadraticMoments}.

\begin{lem}\label{QuadraticCoefficient}
For every $j\ge1$,
\[
 \mu_j|\widehat Q_j|^2
 \le 4+\frac{8}{\sqrt3}\,\delta_\Pi.
\]
\end{lem}

\begin{proof}
If $\widehat Q_j=0$, the estimate is immediate. Otherwise, set
\[
 A=\frac{\widehat Q_j}{|\widehat Q_j|}.
\]
Since $Q$ is symmetric and trace-free, so is $A$, and $|A|=1$.
In particular,
\begin{align*}
 \langle Q,A\rangle=&x^TAx-f\operatorname{tr}A=x^TAx,\\
 \mathbb E_\gamma[\phi_j x^TAx]
 =&\langle\widehat Q_j,A\rangle=|\widehat Q_j|.
\end{align*}
Using $\nabla_\Sigma(x^TAx)=2\Pi Ax$ and integrating by parts gives
\begin{align*}
 \mu_j|\widehat Q_j|
 &=\mathbb E_\gamma[(-\mathcal L\phi_j)x^TAx]\\
 &=2\mathbb E_\gamma[\langle\nabla\phi_j,\Pi Ax\rangle]\\
  &=2\mathbb E_\gamma[\langle\nabla\phi_j,Ax\rangle].
\end{align*}
Since $\mathbb E_\gamma[|\nabla\phi_j|^2]
=\mu_j\mathbb E_\gamma[\phi_j^2]=\mu_j$, Cauchy--Schwarz gives
\begin{align*}
 \mu_j|\widehat Q_j|^2
 &=\frac{4}{\mu_j}
   \left|\int_\Sigma\langle\nabla_\Sigma\phi_j,Ax\rangle\,d\gamma\right|^2\\
 &\le\frac{4}{\mu_j}
   \left(\int_\Sigma|\nabla_\Sigma\phi_j|\,|Ax|\,d\gamma\right)^2\\
 &\le\frac{4}{\mu_j}
   \left(\int_\Sigma|\nabla_\Sigma\phi_j|^2\,d\gamma\right)
   \left(\int_\Sigma|Ax|^2\,d\gamma\right)\\
 &=4\int_\Sigma|Ax|^2\,d\gamma\\
 =4\mathbb E_\gamma[|Ax|^2].
\end{align*}

To evaluate the right-hand side, Lemma~\ref{QuadraticDriftIdentity}
and $\mathbb E_\gamma[f]=1$ give
\[
 \mathbb E_\gamma[xx^T]
 =\widehat Q_0+\mathbb E_\gamma[f]I
 =2\mathbb E_\gamma[\Pi].
\]
Hence
\begin{align*}
 \mathbb E_\gamma[|Ax|^2]
 &=\operatorname{tr}\bigl(A^2\mathbb E_\gamma[xx^T]\bigr)\\
 &=2\operatorname{tr}\bigl(A^2\mathbb E_\gamma[\Pi]\bigr)\\
 &=1+2\bigl\langle A^2-\tfrac14 I,\,
                   \mathbb E_\gamma[\Pi]-\tfrac12 I\bigr\rangle\\
 &\le 1+2\bigl|A^2-\tfrac14 I\bigr|\delta_\Pi,
\end{align*}
where $\operatorname{tr}A^2=1$ and
$\operatorname{tr}(\mathbb E_\gamma[\Pi]-I/2)=0$.

It remains to bound $|A^2-I/4|$. Let $\alpha_1,\ldots,\alpha_4$
be the eigenvalues of $A$, and put
$a=\alpha_1+\alpha_2$, $b=\alpha_1+\alpha_3$,
$c=\alpha_1+\alpha_4$. Since $\sum_i\alpha_i=0$,
\begin{align*}
 (\alpha_1,\alpha_2,\alpha_3,\alpha_4)
 =&\tfrac12(a+b+c,\ a-b-c,\ -a+b-c,\ -a-b+c),\\
a^2+b^2+c^2=&\sum_i\alpha_i^2=1.
\end{align*}
Expanding the four squares gives
\begin{align*}
 \bigl|A^2-\tfrac14 I\bigr|^2
 &=\sum_{i=1}^4(\alpha_i^2-\tfrac14)^2\\
 &=a^2b^2+b^2c^2+c^2a^2\\
 &=\tfrac12\bigl(1-a^4-b^4-c^4\bigr)
 \le\tfrac13,
\end{align*}
since $a^4+b^4+c^4\ge\frac{(a^2+b^2+c^2)^2}{3}=\frac{1}{3}$. Therefore
\[
 \mu_j|\widehat Q_j|^2
 \le4\mathbb E_\gamma[|Ax|^2]
 \le4\left(1+\frac{2}{\sqrt3}\delta_\Pi\right).
\]
\end{proof}

The upper bound in \eqref{RemainingHeatTrace} removes the contribution
of $f-1$. We therefore estimate the coefficient of $Q$ along this
eigenfunction. By Lemma~\ref{LowEntropySphereLemma} and the proof of
Lemma~\ref{QuadraticMoments},
\[
 \mathbb E_\gamma[(f-1)^2]=1-\omega>0.
\]
Choose the orthonormal basis of the eigenspace at $1$ to contain
$$\phi_{j_*}:=(f-1)/\sqrt{1-\omega}.$$

\begin{lem}\label{RadialQuadraticCoefficient}
The coefficient along $\phi_{j_*}$ satisfies
\[
 |\widehat Q_{j_*}|\le 2\delta_\Pi+4\sqrt{\frac{\omega}{3}}.
\]
\end{lem}

\begin{proof}
Assume $\widehat Q_{j_*}\ne0$ and set
$A=\widehat Q_{j_*}/|\widehat Q_{j_*}|$.
As in the proof of Lemma~\ref{QuadraticCoefficient}, since $\mu_{j_*}=1$,
\[
 \tfrac12|\widehat Q_{j_*}|
 =\int_\Sigma\langle Ax,\nabla\phi_{j_*}\rangle\,d\gamma,
 \qquad
 \int_\Sigma |Ax|^2\,d\gamma\le 1+\tfrac{2}{\sqrt3}\delta_\Pi.
\]
Put $U=x/2$ and $V=\nabla\phi_{j_*}=x^\top/(2\sqrt{1-\omega})$.
By $\mathbb E_\gamma[f]=1$ and \eqref{Average_f_and_coordinate},
\begin{align*}
 \int_\Sigma |U|^2\,d\gamma
 &=\mathbb E_\gamma[f]=1, &
 \int_\Sigma |V|^2\,d\gamma
 &=\frac{\mathbb E_\gamma[|x^\top|^2]}{4(1-\omega)}=1,\\
 \int_\Sigma\langle U,V\rangle\,d\gamma
 &=\frac{\mathbb E_\gamma[|x^\top|^2]}{4\sqrt{1-\omega}}
 =\sqrt{1-\omega}.
\end{align*}
Since $\mathbb E_\gamma[xx^T]=2\mathbb E_\gamma[\Pi]$ and
$\operatorname{tr}A=0$,
\[
 \tau:=\int_\Sigma\langle Ax,U\rangle\,d\gamma
 =\tfrac12\langle A,\mathbb E_\gamma[xx^T]\rangle
 =\langle A,\mathbb E_\gamma[\Pi]-\tfrac12 I\rangle,
 \qquad |\tau|\le\delta_\Pi.
\]
Subtract the $L^2(d\gamma)$ projections of $Ax$ and $V$ onto $U$ by
setting $Y=Ax-\tau U$ and $Z=V-\sqrt{1-\omega}\,U$. Then
\begin{align*}
 \int_\Sigma |Y|^2\,d\gamma
 &=\int_\Sigma |Ax|^2\,d\gamma-\tau^2
 \le 1+\tfrac{2}{\sqrt3}\delta_\Pi-\tau^2,\\
 \int_\Sigma |Z|^2\,d\gamma&=1-(1-\omega)=\omega.
\end{align*}
Cauchy--Schwarz gives
\begin{align*}
 \tfrac12|\widehat Q_{j_*}|
 &=\tau\sqrt{1-\omega}+\int_\Sigma\langle Y,Z\rangle\,d\gamma\\
 &\le |\tau|\sqrt{1-\omega}
 +\left(\int_\Sigma |Y|^2\,d\gamma\right)^{1/2}
  \left(\int_\Sigma |Z|^2\,d\gamma\right)^{1/2}\\
 &\le |\tau|\sqrt{1-\omega}
     +\sqrt{\omega}\sqrt{1+2\delta_\Pi/\sqrt3-\tau^2}.
\end{align*}
Since
\[
 1+2\delta_\Pi/\sqrt3
 =\delta_\Pi^2+4/3-(\delta_\Pi-1/\sqrt3)^2,
\]
the inequality $\sqrt{u+v}\le\sqrt u+\sqrt v$ and a final
Cauchy--Schwarz inequality give
\begin{align*}
 \tfrac12|\widehat Q_{j_*}|
 &\le |\tau|\sqrt{1-\omega}
   +\sqrt{\delta_\Pi^2-\tau^2}\sqrt{\omega}
   +2\sqrt{\frac{\omega}{3}}\\
 &\le \sqrt{\tau^2+(\delta_\Pi^2-\tau^2)}
        \sqrt{(1-\omega)+\omega}+2\sqrt{\frac{\omega}{3}}\\
 &=\delta_\Pi+2\sqrt{\frac{\omega}{3}}.
\end{align*}
\end{proof}

We now combine the spectral sums from Lemma~\ref{QuadraticMoments}
with the upper bounds on the projection coefficients from the preceding
two lemmas to obtain a lower bound for the remaining heat trace.

\begin{prop}\label{QuadraticHeatTraceLowerBound}
For every $t>0$,
\begin{equation}\label{RemainingHeatTraceLower}
 \left(4+\frac{8}{\sqrt3}\delta_\Pi\right)
 \left(\sum_{\mu_j>1/2}e^{-t\mu_j}-e^{-t}\right)
 \ge
 \frac{s e^{-ts}}{s-\tfrac12}
 \left(8-\frac23\omega-8\delta_\Pi\sqrt{\frac{\omega}{3}}\right),
\end{equation}
where
\[
 s=1+\frac{2(1-\delta_\Pi^2)+4\omega}
              {8-\frac23\omega-8\delta_\Pi\sqrt{\frac{\omega}{3}}}.
\]
Since $0\le\delta_\Pi\le1$ and $0\le\omega<1$, the denominator
in the definition of $s$ is at least $8-\tfrac23-8/\sqrt3>0$,
and the numerator of the fraction is nonnegative. Thus $s\ge1$.
\end{prop}

\begin{proof}
We first estimate the sum of the squared coefficients with weights
$\mu_j-\tfrac12$. Removing the terms with $\mu_j\le\tfrac12$ can
only increase this sum. Removing the direction $f-1$ subtracts
$\tfrac12|\widehat Q_{j_*}|^2$, since $\mu_{j_*}=1$.
Thus Lemmas~\ref{QuadraticMoments} and~\ref{RadialQuadraticCoefficient}
give
\begin{align}\label{TotalWeightBound}
 \sum_{\substack{\mu_j>1/2\\j\ne j_*}}
       (\mu_j-\tfrac12)|\widehat Q_j|^2
 &\ge \sum_{j\ge1}(\mu_j-\tfrac12)|\widehat Q_j|^2
       -\tfrac12|\widehat Q_{j_*}|^2\\\nonumber
 &\ge (20-4\omega)-\tfrac12(24-12\omega-4\delta_\Pi^2)
       -\tfrac12\bigl(2\delta_\Pi+4\sqrt{\frac{\omega}{3}}\bigr)^2\\\nonumber
 &=8-\tfrac23\omega-8\delta_\Pi\sqrt{\frac{\omega}{3}}.
\end{align}
This is positive since $0\le\omega<1$ and
$4-4\delta_\Pi^2\ge0$ by Lemma~\ref{QuadraticMoments}.

We next estimate the mean eigenvalue with these weights.
For $\mu_j\le\tfrac12$, the product
$(\mu_j-1)(\mu_j-\tfrac12)$ is nonnegative, and it vanishes
at $\mu_{j_*}=1$. Hence Lemma~\ref{QuadraticMoments} gives
\begin{align}\label{MeanEigenvalueWeight}
 \sum_{\substack{\mu_j>1/2\\j\ne j_*}}
       (\mu_j-1)(\mu_j-\tfrac12)|\widehat Q_j|^2
       &= \sum_{\substack{\mu_j>1/2\\j\ne j_*}}
       \bigl((\mu_j-1)^2+\tfrac12(\mu_j-1)\bigr)|\widehat Q_j|^2\\\nonumber
 &\le \sum_{j\ge1}
       \bigl((\mu_j-1)^2+\tfrac12(\mu_j-1)\bigr)|\widehat Q_j|^2\\\nonumber
 &=4-4\delta_\Pi^2
   +\tfrac12\bigl[(20-4\omega)-(24-12\omega-4\delta_\Pi^2)\bigr]\\\nonumber
 &=2(1-\delta_\Pi^2)+4\omega.
\end{align}
\eqref{MeanEigenvalueWeight} dividing by the total weight bound \eqref{TotalWeightBound} shows that the
weighted mean of $\mu_j-1$ is at most $s-1$. Thus the weighted
mean of $\mu_j$ is at most $s$.

The bound Lemma~\ref{QuadraticCoefficient} gives
\begin{align}\label{ApplyingProjectionBound}
 &\qquad\left(4+\frac{8}{\sqrt3}\delta_\Pi\right)
 \left(\sum_{\mu_j>1/2}e^{-t\mu_j}-e^{-t}\right)\\\nonumber
 &=\sum_{\mu_j>1/2}
   \left(4+\frac{8}{\sqrt3}\delta_\Pi\right)e^{-t\mu_j}
   -\left(4+\frac{8}{\sqrt3}\delta_\Pi\right)e^{-t\mu_{j_*}}\\\nonumber
 &=\sum_{\substack{\mu_j>1/2\\j\ne j_*}}
   \left(4+\frac{8}{\sqrt3}\delta_\Pi\right)e^{-t\mu_j}\\\nonumber
 &\ge\sum_{\substack{\mu_j>1/2\\j\ne j_*}}
   \mu_j|\widehat Q_j|^2 e^{-t\mu_j}.
 \end{align}
 Finally, the function
\[
 z\longmapsto g(z)= \frac{z e^{-tz}}{z-\tfrac12}
 =e^{-tz}\left(1+\frac{1}{2z-1}\right)
\]
satisfies
\begin{align*}
 \frac{d}{dz}g(z)
 &=-e^{-tz}\left[
 t\left(1+\frac{1}{2z-1}\right)
 +\frac{2}{(2z-1)^2}\right]<0,\\
 \frac{d^2}{dz^2}g(z)
 &=e^{-tz}\left[
 t^2\left(1+\frac{1}{2z-1}\right)
 +\frac{4t}{(2z-1)^2}
 +\frac{8}{(2z-1)^3}\right]>0.
\end{align*}
Thus $g$ is strictly decreasing and convex on $(\tfrac12,\infty)$.

In the following sums, $j$ ranges over $\mu_j>\tfrac12$ with $j\ne j_*$.
Write $w_j=(\mu_j-\tfrac12)|\widehat Q_j|^2$. By
\eqref{TotalWeightBound}, $\sum_j w_j>0$, and the weighted mean satisfies
\begin{align*}
 \bar\mu
 =&\frac{\sum_j \mu_j w_j}{\sum_j w_j}\\
 =&1+\frac{\sum_j(\mu_j-1)w_j}{\sum_j w_j}\\
 \le& 1+\frac{2(1-\delta_\Pi^2)+4\omega}
              {8-\tfrac23\omega-8\delta_\Pi\sqrt{\frac{\omega}{3}}}\qquad\text{(using \eqref{MeanEigenvalueWeight} and \eqref{TotalWeightBound})}\\
 =&s.
\end{align*}

Applying Jensen's inequality with the weights $w_j/\sum_k w_k$ gives 
\begin{align}\label{JensenEstimate}
 \frac{\sum_j \mu_j e^{-t\mu_j}|\widehat Q_j|^2}{\sum_k w_k}
 &=\sum_j \frac{w_j}{\sum_k w_k}
          \frac{\mu_j e^{-t\mu_j}}{\mu_j-\tfrac12}
          \\\nonumber
          &=\sum_j \frac{w_j}{\sum_k w_k}\,g(\mu_j)\\\nonumber
 &\ge g\!\left(\frac{\sum_j w_j\mu_j}{\sum_k w_k}\right)\\\nonumber
 &= g(\bar\mu)\\\nonumber
 &\ge \frac{\bar\mu e^{-t\bar\mu}}{\bar\mu-\tfrac12}\\\nonumber
 &\ge \frac{s e^{-ts}}{s-\tfrac12}
       \qquad\text{(by monotonicity, since $\bar\mu\le s$).}
\end{align}
By \eqref{ApplyingProjectionBound}, the left-hand side of
\eqref{RemainingHeatTraceLower} is at least
$\sum_j \mu_j e^{-t\mu_j}|\widehat Q_j|^2$, which by
\eqref{JensenEstimate} is at least
$\frac{s e^{-ts}}{s-\tfrac12}\sum_k w_k$.
Substituting the lower bound for $\sum_k w_k$ from
\eqref{TotalWeightBound} proves \eqref{RemainingHeatTraceLower}.
\end{proof}

\section{Proof of Theorem~\ref{main}}
\label{ProofMain}
We use \eqref{RemainingHeatTraceLower} and
\eqref{RemainingHeatTrace} against each other to prove the rigidity of round two sphere.
\begin{proof}
Suppose to the contrary that $\Sigma$ is nonround and $\lambda(\Sigma)\le\frac{4}{e}$.

For every $t>0$, \eqref{RemainingHeatTraceLower} and
\eqref{RemainingHeatTrace} together give,
\begin{align*}
 \frac{s e^{-ts}}{s-\tfrac12}
 \frac{8-\tfrac23\omega-8\delta_\Pi\sqrt{\frac{\omega}{3}}}
      {4+8\delta_\Pi/\sqrt3}
 &\le \sum_{\mu_j>1/2} e^{-t\mu_j}-e^{-t}
 < \frac{\lambda(\Sigma)}{(1-e^{-t/2})^2}
    -\frac{2e^{-t}\mathcal W(\Sigma)}{(1-e^{-t})^2}
    -1-6e^{-t/2}-e^{-t}.
\end{align*}
Taking $t=4\log 2$, so that $e^{-t/2}=1/4$ and $e^{-t}=1/16$, gives
\begin{align}\label{ContradictingInequality}
 \frac{s\,16^{-s}}{s-\tfrac12}
 \frac{8-\tfrac23\omega-8\delta_\Pi\sqrt{\frac{\omega}{3}}}
      {4+8\delta_\Pi/\sqrt3}
 &\le \sum_{\mu_j>1/2}16^{-\mu_j}-\frac1{16}
 <\frac4e\left(\frac{16}{9}-\frac{32}{225}\omega\right)
   -\frac{41}{16},
\end{align}
where we used $\mathcal W(\Sigma)=\lambda(\Sigma)\omega$ and
$0\le\omega<1$.

To estimate the left-hand side, observe that for $1\le s\le3/2$,
\begin{align}\label{FinalLHS}
 \frac{s\,16^{-s}}{s-\tfrac12}
 \ge \frac{3}{128}e^{(3/2-s)\log16}
 \ge \frac{3e\log2}{64}(3-2s),
\end{align}
using $e^v\ge ev$ when $v\geq0$. 

The same lower bound holds for $s\ge3/2$,
since its right-hand side is then nonpositive.

By the first inequality of \eqref{ContradictingInequality} at $t=4\log 2$ and \eqref{FinalLHS}, we have
\begin{align}\label{Contradict_L}
 \sum_{\mu_j>1/2}16^{-\mu_j}-\frac1{16}
 \ge \frac{3e\log 2}{64}\,
 \frac{(3-2s)(8-\tfrac23\omega-8\delta_\Pi\sqrt{\frac{\omega}{3}})}
      {4+8\delta_\Pi/\sqrt3}.
\end{align}
We now estimate the numerator of the fraction multiplying
$\frac{3e\log 2}{64}$ on the right-hand side of \eqref{Contradict_L}.
Substituting $s$ from Proposition~\ref{QuadraticHeatTraceLowerBound}
into this numerator and completing the square gives
\begin{align}\label{FinalNumerator}
 &(3-2s)\left(8-\tfrac23\omega-8\delta_\Pi\sqrt{\frac{\omega}{3}}\right)\\\nonumber
 &=8-\tfrac23\omega-8\delta_\Pi\sqrt{\frac{\omega}{3}}
   -2\bigl(2(1-\delta_\Pi^2)+4\omega\bigr)
   \qquad\text{(by Proposition~\ref{QuadraticHeatTraceLowerBound})}\\\nonumber
 &=4\delta_\Pi^2+4-\tfrac{26}{3}\omega
   -\frac{8\delta_\Pi}{\sqrt3}\sqrt{\omega}\\\nonumber
 &=\left(4\delta_\Pi^2-\frac{8\delta_\Pi}{\sqrt3}+\frac43\right)
   +\frac83-\frac{26}{3}\omega
   +\frac{8\delta_\Pi}{\sqrt3}(1-\sqrt{\omega})\\\nonumber
 &=4\left(\delta_\Pi-\frac1{\sqrt3}\right)^2
   +\frac83-\frac{26}{3}\omega
   +\frac{8\delta_\Pi}{\sqrt3}(1-\sqrt{\omega})\\\nonumber
 &\ge \frac83-\frac{26}{3}\omega
   +\frac{8\delta_\Pi}{\sqrt3}(1-\sqrt{\omega}).
\end{align}
Since
\[
 1-\sqrt{\omega}-\frac{4-13\omega}{6}
 =\frac{2-6\sqrt{\omega}+13\omega}{6}
 =\frac{(3\sqrt{\omega}-1)^2+4\omega+1}{6}\ge0
\]
and $\delta_\Pi\ge0$, the last expression satisfies
\begin{align*}
 \frac83-\frac{26}{3}\omega
 +\frac{8\delta_\Pi}{\sqrt3}(1-\sqrt{\omega})
 &\ge 4\cdot\frac{4-13\omega}{6}
      +\frac{8\delta_\Pi}{\sqrt3}\cdot\frac{4-13\omega}{6}\\
 &=\left(4+\frac{8\delta_\Pi}{\sqrt3}\right)\frac{4-13\omega}{6},
\end{align*}
and so \eqref{FinalNumerator} becomes
\begin{align}\label{FinalNumeratorBound}
 &(3-2s)\left(8-\tfrac23\omega-8\delta_\Pi\sqrt{\frac{\omega}{3}}\right)\\\nonumber
 &=4\left(\delta_\Pi-\tfrac1{\sqrt3}\right)^2
   +\tfrac83-\tfrac{26}{3}\omega
   +\frac{8\delta_\Pi}{\sqrt3}(1-\sqrt\omega)\\\nonumber
 &\ge \left(4+\frac{8\delta_\Pi}{\sqrt3}\right)\frac{4-13\omega}{6}.
\end{align}
Substituting \eqref{FinalNumeratorBound} into \eqref{Contradict_L} gives
\begin{align*}
 \frac{e\log 2}{128}(4-13\omega)
 &=\frac{3e\log 2}{64}\cdot\frac{4-13\omega}{6}\\
& \le \sum_{\mu_j>1/2}16^{-\mu_j}-\frac1{16}\\
&<\frac4e\left(\frac{16}{9}-\frac{32}{225}\omega\right)
   -\frac{41}{16}\qquad\text{(by the second inequality of \eqref{ContradictingInequality})}\\
 &=\left(\frac{64}{9e}-\frac{41}{16}\right)
    -\frac{128}{225e}\omega\\
 &<\frac{e\log 2}{128}(4-13\omega),
\end{align*}
where the last inequality uses
$\frac{64}{9e}-\frac{41}{16}<\frac{e\log 2}{32}$,
$\frac{128}{225e}>\frac{13e\log 2}{128}$, and $\omega\ge0$.
This contradiction proves that every nonround $\Sigma$ has entropy
strictly greater than $\frac{4}{e}$, while the round shrinking two-sphere
has entropy $\Lambda_2=\frac{4}{e}$. 

Since the eigenvalue count in Lemma~\ref{LowEntropySphereLemma}
satisfies $\frac{27}{e}-3<7$ and the final strict comparison has a positive
margin uniform in $0\le\omega<1$, the same contradiction holds under
$\lambda(\Sigma)\le \frac{4}{e}+\varepsilon$ for some universal $\varepsilon>0$.

\end{proof}

%----------------------------------------------------
\makeatletter
\def\@listi{%
  \itemsep=0pt
  \parsep=1pt
  \topsep=1pt}
\makeatother
{\fontsize{10}{11}\selectfont

}
\printaddress


\begin{thebibliography}{99}

\bibitem{BernsteinConformalVolume}
J.~Bernstein.
Li--Yau conformal volume and Colding--Minicozzi entropy of self-shrinkers.
\emph{arXiv:2407.02332} (2024).

\bibitem{BW}
J.~Bernstein and L.~Wang.
A sharp lower bound for the entropy of closed hypersurfaces
up to dimension six.
\emph{Invent. Math.} \textbf{206} (2016), no.~3, 601--627.

\bibitem{BWHausdorff}
J.~Bernstein and L.~Wang.
Hausdorff stability of the round two-sphere under small perturbations
of the entropy.
\emph{Math. Res. Lett.} \textbf{25} (2018), no.~2, 347--365.

\bibitem{BerardHelffer}
P.~B\'erard and B.~Helffer.
Upper bounds on eigenvalue multiplicities for spheres
and plane domains revisited.
\emph{arXiv:2202.06587}.

\bibitem{BrendleShrinker}
S.~Brendle.
Embedded self-similar shrinkers of genus $0$.
\emph{Ann. of Math.} (2) \textbf{183} (2016), no.~2, 715--728.

\bibitem{CM}
T.~H.~Colding and W.~Minicozzi II. Generic mean curvature flow I: generic singularities. \emph{Ann. of Math.} 175:2 (2012), 755--833.

\bibitem{CMGaussianWillmore}
T.~H.~Colding and W.~P.~Minicozzi~II.
Entropy and codimension bounds for generic singularities.
\emph{arXiv:1906.07609}.

\bibitem{CMComplexity}
T.~H.~Colding and W.~P.~Minicozzi~II.
Complexity of parabolic systems.
\emph{Publ. Math. Inst. Hautes \'Etudes Sci.}
\textbf{132} (2020), 83--135.

\bibitem{CIMW}
T.~H.~Colding, T.~Ilmanen, W.~P.~Minicozzi~II, and B.~White.
The round sphere minimizes entropy among closed self-shrinkers.
\emph{J. Differential Geom.} \textbf{95} (2013), no.~1, 53--69.

\bibitem{HHN}
M.~Hoffmann-Ostenhof, T.~Hoffmann-Ostenhof, and N.~Nadirashvili.
On the multiplicity of eigenvalues of the Laplacian on surfaces.
\emph{Ann. Global Anal. Geom.} \textbf{17} (1999), no.~1, 43--48.

\bibitem{HuiskenMonotonicity}
G.~Huisken.
Asymptotic behavior for singularities of the mean curvature flow.
\emph{J. Differential Geom.} \textbf{31} (1990), no.~1, 285--299.

\bibitem{Stone}
A.~Stone.
A density function and the structure of singularities of the mean
curvature flow.
\emph{Calc. Var. Partial Differential Equations}
\textbf{2} (1994), no.~4, 443--480.



\bibitem{WangHausdorff}
S.~Wang.
Round spheres are Hausdorff stable under small perturbation of entropy.
\emph{J. Reine Angew. Math.} \textbf{758} (2020), 261--280.


\bibitem{ZhuEntropy}
J.~J.~Zhu.
On the entropy of closed hypersurfaces and singular self-shrinkers.
\emph{J. Differential Geom.} \textbf{114} (2020), no.~3, 551--593.


\end{thebibliography}
\end{document}